\documentclass[11pt]{article}
\usepackage[numbers, sort&compress]{natbib}
\usepackage[T1]{fontenc}
\usepackage{fullpage}
\usepackage{amsmath,amssymb,amsthm,mathtools}
\usepackage{booktabs,graphicx}
\usepackage{longtable}
\usepackage{enumitem}
\usepackage{mathrsfs}
\usepackage{microtype}
\usepackage{xcolor}
\usepackage[colorlinks=true,linkcolor=blue,citecolor=blue,urlcolor=blue]{hyperref}
\usepackage{float}

\newtheorem{theorem}{Theorem}

\newtheorem{corollary}{Corollary}
\newtheorem{proposition}{Proposition}
\newcounter{algorithm}

\newcommand{\1}{\mathbf 1}

\newcommand{\var}{\operatorname{Var}}
\newcommand{\E}{\mathbb{E}}
\newcommand{\eps}{\varepsilon}

\newcommand{\cP}{\mathscr P}
\newcommand{\kl}{D_{\mathrm{KL}}}

\title{Finite-Sample Lower Bounds for Estimating the Relative Variance in Importance Sampling}

\author{
Elai Ben Gal\thanks{
Department of Mathematics, Stanford University.
\texttt{bengal@stanford.edu}
}
}
\date{}

\begin{document}
\maketitle

\begin{abstract}
An importance sampling estimator of a rare-event probability $p$ has relative root mean squared error $\sqrt{V/n}$, where $V$ is the relative variance of the samples. We ask whether $V$ can be bounded above from the observed terms, assuming they lie in a known interval $[0,B]$. We prove that any upper bound valid for every distribution on $[0,B]$ must, with high probability, be at least the relative variance of nearby contaminated distributions, which the sample cannot rule out because the contamination rarely appears in it. For rare events with $V$ sufficiently small compared to $B/p$, a constant-factor upper bound requires at least on the order of $(B/p)^2/V$ observations, compared with $V/\delta^2$ observations for estimating $p$ with relative root mean squared error $\delta$. We show that the contaminated distributions can arise from actual importance samplers, construct a valid upper bound using Hoeffding's inequality, and extend the bound to the general, unbounded importance sampling case. In numerical examples the two sample requirements differ by factors of roughly $10^{8}$.
\end{abstract}

\section{Introduction}
Importance sampling is used to estimate rare-event probabilities in cases where Monte Carlo sampling is computationally infeasible or inefficient. Instead of sampling from the original probability measure $P$, one samples from an alternative measure $Q$ under which the rare event is much more likely, and weighs each sample by the likelihood ratio. Let $A$ be the rare event in question and let $p = P(A)$. If $Y_i \sim Q$, define the importance sampling term as usual
\[
X_i = \1_A(Y_i) \frac{dP}{dQ}(Y_i).
\]
The importance sampling estimator is the empirical mean 
\[
\hat p_n = \frac 1n \sum_{i=1}^n X_i.
\]
Although it is easy to see that $\hat p_n$ is unbiased, a potential hindrance to importance sampling methods comes from cases where the $X_i$ have high variance. In that case, since $\var_Q(\hat p_n) ={\var_Q(X_i)}/{n},$ $\hat p_n$ can fluctuate substantially depending on realizations, and many samples may be needed before $\hat p_n$ is sufficiently close to $p$. 
For rare events, ordinary variance may be misleading as it is heavily influenced by the scale of the probability $p$,\footnote{Consider for example the variance of a Bernoulli random variable with success probability $p$ as $p$ goes to 0.} it is thus standard to refer instead to the \textit{relative variance} (also called the \textit{squared coefficient of variation}),
\[
V := \frac{\var_Q(X_i)}{\E_Q[X_i]^2} =
\frac{\var_Q(X_i)}{p^2} =
\frac{\E_Q[X_i^2]}{p^2}-1.
\]
The \textit{relative (root) mean squared error} of an estimator is directly related to relative variance by 
\[
\operatorname{rMSE}(\hat p_n)=\frac{\E_Q[(\hat p_n - p)^2]}{p^2} = \frac{V}{n}, 
\qquad \quad
\operatorname{rRMSE}(\hat p_n)=\frac{\sqrt{\E_Q[(\hat p_n - p)^2]}}{p} = \sqrt{\frac{V}{n}}.
\]
Thus, if $V$ is small, one can estimate $p$ accurately with relatively few samples. If $V$ is large, many more samples may be required. We study whether, after running an importance sampler, one can conclude from the observed samples that $V$ is small. In particular, we want to find an upper bound $U$ for $V$ so that given the observed data and a chosen failure probability $\eta$, 
\[
\Pr\{U \ge V\} \ge 1-\eta,
\]
for every admissible distribution of $X$.

\section{Theory}
In the following, we formalize the importance sampling environment and provide an example that illustrates our problem. Suppose $X_1,\dots,X_m$ are i.i.d. copies of $X$ under $Q$, and let $\nu = \mathcal L_Q(X)$ denote their distribution. We assume that $0 \le X \le B$, where $B$ is a deterministic constant.\footnote{As will be discussed below, without an upper-tail restriction, an arbitrarily small amount of probability mass could be placed at an arbitrarily large value, making the relative variance arbitrarily large while remaining almost invisible to a finite sample. We will see however that this does not stop us from using the bounds we acquire in general importance sampling scenarios.} We use $n$ for the number of observations used to form $\hat p_n$, and $m$ for the number of observations available when trying to bound its relative variance. These may in practice be the same observations.

Let $V(\nu)$ denote the relative variance of a random variable with distribution $\nu$:
\[
V(\nu) = \frac{\var_\nu(X)}{\E_\nu[X]^2} = \frac{\E_\nu[X^2]}{\E_\nu[X]^2}-1.
\]
We wish to find an upper bound $U = U(X_1,\dots,X_m)$ for the relative variance $V(\nu)$. The bound may also use $B,\, m,$ and the failure probability $\eta$, but does not use $p$. We require this bound to hold for any distribution $\nu$ of $X$ supported on $[0,B]$.

At first glance, it seems that the known upper bound $B$ makes this problem simple. However, the issue is that observations that matter most for the second moment may not appear in the sample. To see this, consider the following example. Let our observations $X_i$ come from an initial distribution $\nu_0$, and form the ``nearby'' contaminated distribution
\[
\nu_\eps = (1-\eps)\nu_0 + \eps \delta_B, \qquad 0\le \eps\le 1,
\]
where $\delta_B$ is a point mass at $B$. If the observations were instead drawn from $\nu_\eps$, then with probability $(1-\eps)^m$, all $m$ draws would come from the $\nu_0$ component. Conditional on this event, the observed data under $\nu_\eps$ is distributed exactly as it would be under $\nu_0$, making it impossible to tell whether the data came from $\nu_0$ or from $\nu_\eps$ based on the observed sample alone. Yet these two distributions may have very different relative variances, as the additional point mass contributes $\eps B^2$ to the second moment, which may be very large. To see this, we calculate:
\[
\E_{\nu_\eps}[X] = (1-\eps)\E_{\nu_0}[X] + \eps B, \qquad 
\E_{\nu_\eps}[X^2] = (1-\eps)\E_{\nu_0}[X^2] + \eps B^2.
\]
Therefore,
\[
V(\nu_\eps) = \frac{(1-\eps)\E_{\nu_0}[X^2] + \eps B^2}{((1-\eps)\E_{\nu_0}[X] + \eps B)^2} -1.
\]
Taylor expanding around $\varepsilon = 0$ gives
\begin{align*}
V(\nu_\varepsilon)
&=
V(\nu_0)
+
\varepsilon
\left[
\left(\frac{B}{\mathbb{E}_{\nu_0}[X]}\right)^2
-
2\bigl(V(\nu_0)+1\bigr)
\frac{B}{\mathbb{E}_{\nu_0}[X]}
+
\bigl(V(\nu_0)+1\bigr)
\right]
+
O(\varepsilon^2)
\\
&=
V(\nu_0)
+
\varepsilon
\left(\frac{B}{\mathbb{E}_{\nu_0}[X]}\right)^2
\left[
1
-
2\bigl(V(\nu_0)+1\bigr)
\frac{\mathbb{E}_{\nu_0}[X]}{B}
+
\bigl(V(\nu_0)+1\bigr)
\left(\frac{\mathbb{E}_{\nu_0}[X]}{B}\right)^2
\right]
+
O(\varepsilon^2).
\end{align*}
In importance sampling regimes, $\E_{\nu_0}[X] =p$ may be very small, while $B$ may generally be very large, and an effective sampler also has $V(\nu_0)$ of moderate size. Thus, it is reasonable to assume that $B/\E_{\nu_0}[X]$ is much larger compared to $V(\nu_0)+1$, making 
\[
\left.
\frac{d}{d\varepsilon}V(\nu_\varepsilon)
\right|_{\varepsilon=0}
=
\left(\frac{B}{\mathbb{E}_{\nu_0}[X]}\right)^2
\left[
1+
O\left(
\bigl(V(\nu_0)+1\bigr)
\frac{\mathbb{E}_{\nu_0}[X]}{B}
\right)
\right]
\approx 
\left(\frac{B}{\mathbb{E}_{\nu_0}[X]}\right)^2
\]
So, for small $\eps$, one has
\[
V(\nu_\eps) \approx V(\nu_0)+\eps \left(\frac{B}{\mathbb{E}_{\nu_0}[X]}\right)^2.
\]
This may be a considerable difference, and thus we wish to not only find an upper bound on the relative variance, but also understand how many observations are necessary before the bound is sufficiently tight. 

We show that this number can be arbitrarily larger than the number of observations needed to estimate $p$ accurately. We first prove that any $U$ satisfying the requirement is usually at least $V(\nu_\varepsilon)$ on data from $\nu_0$, and derive from this how many observations are needed before $U$ can be within a constant factor of $V(\nu_0)$. We then show that the distributions used in this argument can arise from actual importance samplers, construct a $U$ that satisfies the requirement from the observations, and show how the bounded setting can be obtained in general importance sampling using a defensive mixture. Finally, we compare the two sample sizes in examples where $p$ and $V$ are known exactly (Appendix~\ref{sec:experiments}).

\subsection{Lower bounds}

Let $\cP([0,B])$ denote the space of all probability measures supported on $[0,B]$, and let 
$$\cP([0,B])_+ :=\{\nu \in \cP([0,B]) : \E_\nu[X] >0\}.$$
Our upper bound is the random variable $U: [0,B]^m \to [0,\infty]$ satisfying
\begin{equation} \label{eq:upper_bound}
    \inf_{\nu\in \cP([0,B])_+} \Pr_\nu\{U(X_1,\dots,X_m) \ge V(\nu)\} \ge 1-\eta .
\end{equation}
We now show that $U$ remains large for samples from $\nu_0$ whenever a nearby contaminated distribution $\nu_\eps$ has much larger relative variance.

\begin{theorem}\label{thm_1}
    Fix $B\in (0,\infty)$, $m\in \mathbb N$, $\eta\in(0,1)$, and suppose that $U:[0,B]^m \to [0,\infty]$ satisfies \eqref{eq:upper_bound}. Then for every $\nu_0 \in \cP([0,B])_+$ and every $\eps \in (0,1)$, 
    \[
    \Pr_{\nu_0} \left\{U \ge V(\nu_\eps)\right\}
    \ge
    1- \frac{\eta}{(1-\eps)^m}.
    \]
    The lower bound is nontrivial when $(1-\eps)^m > \eta$.
\end{theorem}
\begin{proof}
    We have 
    \[
    \Pr_{\nu_{\eps}} \{U < V(\nu_\eps)\} \le \eta.
    \]
    The probability that all $m$ samples are generated from the $\nu_0$ component of $\nu_\eps$ is $(1-\eps)^m$. Conditional on this event, the samples observed have exactly distribution $\nu_0$. Hence
    \begin{align*}
        \eta &\ge \Pr_{\nu_\eps}\{U < V(\nu_\eps)\} \\
        & \ge \Pr_{\nu_\eps}\{U < V(\nu_\eps) \cap \text{ all $m$ samples drawn from $\nu_0$ component}\} \\
        & = (1-\eps)^m \Pr_{\nu_0}\{U < V(\nu_\eps)\}.
    \end{align*}
    After taking complements
    \[
    \Pr_{\nu_0}\{U \ge V(\nu_\eps)\} \ge 1-\frac{\eta}{(1-\eps)^m}.
    \]
\end{proof}
We now invert the theorem into a lower bound on $m$.
\begin{corollary}\label{cor:sample_size}
    Assume the conditions of Theorem~\ref{thm_1}. Fix $c>1$ and
    $\beta\in(0,1-\eta)$, and suppose $V(\nu_0)>0$ and
    \[
    \Pr_{\nu_0}\{U\le cV(\nu_0)\}\ge 1-\beta.
    \]
    Then, for every $\eps\in(0,1)$ such that
    \[
    V(\nu_\eps)>cV(\nu_0),
    \]
    we have
    \[
    m\ge
    \frac{\log(\eta/(1-\beta))}
         {\log(1-\eps)}.
    \]
    Furthermore, if the set $\{\eps\in(0,1):V(\nu_\eps)>cV(\nu_0)\}$
    is nonempty, we may take
    \[
    \eps_c
    =
    \inf\{\eps\in(0,1):V(\nu_\eps)>cV(\nu_0)\},
    \]
    then
    \[
    m\ge
    \frac{\log(\eta/(1-\beta))}
         {\log(1-\eps_c)}.
    \]
\end{corollary}

\begin{proof}
    Fix $\eps\in(0,1)$ such that
    $V(\nu_\eps)>cV(\nu_0)$. Then
    \[
    \{U\ge V(\nu_\eps)\}
    \subseteq
    \{U>cV(\nu_0)\}.
    \]
    By Theorem~\ref{thm_1},
    \[
    1-\frac{\eta}{(1-\eps)^m}
    \le
    \Pr_{\nu_0}\{U>cV(\nu_0)\}
    \le \beta.
    \]
    Hence
    \[
    (1-\eps)^m\le \frac{\eta}{1-\beta}.
    \]
    Taking logarithms gives
    \[
    m\ge
    \frac{\log(\eta/(1-\beta))}
         {\log(1-\eps)}.
    \]

    Now suppose the set $\{\eps\in(0,1):V(\nu_\eps)>cV(\nu_0)\}$
    is nonempty. Since $V(\nu_0)<cV(\nu_0)$ and
    $V(\nu_\eps)$ is continuous in $\eps$, we have $\eps_c>0$.
    Also $\eps_c<1$ because the set is nonempty.

    Choose a sequence $\eps_k$ in this set with
    $\eps_k\to\eps_c$. Applying the above bound to each $\eps_k$ and taking
$k\to\infty$ gives
    \[
    m
    \ge
    \lim_{k\to\infty}
    \frac{\log(\eta/(1-\beta))}
         {\log(1-\eps_k)}
    =
    \frac{\log(\eta/(1-\beta))}
         {\log(1-\eps_c)}.
    \]
\end{proof}

Since for small $\eps>0$ one has $\log(1-\eps)=-\eps+O(\eps^2)$, Corollary~\ref{cor:sample_size} gives a lower bound for $m$ of order $1/\eps$. We now wish to express this bound for $m$ only in terms of the mean, relative variance, and $B$. 
\begin{corollary}\label{cor:scaling}
Assume the conditions of Corollary~\ref{cor:sample_size}. Fix $c>1$ and $\beta \in (0, 1-\eta)$, and suppose $V(\nu_0)>0$ and 
\[
\Pr_{\nu_0}\{U \le cV(\nu_0)\}
\ge1-\beta.
\]
Whenever
\[
\frac{B}{\E_{\nu_0}[X]} \gg V(\nu_0) +  1,
\]
we have 
\[
m = \Omega\left(\frac{1}{V(\nu_0)}\left(\frac{B}{\E_{\nu_0}[X]}\right)^2\right).
\]
\end{corollary}

\begin{proof}
Take
\[
\eps = cV(\nu_0)\left(\frac{\E_{\nu_0}[X]}{B}\right)^2.
\]
Dividing through by $\E_{\nu_0}[X]^2$ in $V(\nu_\eps)+1$ gives
\[
V(\nu_\eps) +1 = \frac{(1-\eps) (V(\nu_0) + 1) + \eps \left(\frac{B}{\E_{\nu_0}[X]}\right)^2}{\left[1+\eps\left(\frac{B}{\E_{\nu_0}[X]} -1\right)\right]^2}.
\]
First, considering the denominator, 
\[
0 \le \eps\left(\frac{B}{\E_{\nu_0}[X]} -1\right) \le cV(\nu_0)\frac{\E_{\nu_0}[X]}{B},
\]
which is small under our assumption, making the denominator approximately $1$, and in particular
\[
\left[1+\eps\left(\frac{B}{\E_{\nu_0}[X]} -1 \right)\right]^{-2}
=
1 + O\left(V(\nu_0)\frac{\E_{\nu_0}[X]}{B}\right).
\]
Next, we consider the numerator. By our choice of $\eps$, 
\[
\eps\left(\frac{B}{\E_{\nu_0}[X]}\right)^2 = cV(\nu_0),
\]
making the numerator
\[
(1-\eps)(V(\nu_0) + 1) + cV(\nu_0) = 1+ (1+c)V(\nu_0) - \eps(V(\nu_0)+1).
\]
we assess the contamination term, 
\[
\eps(V(\nu_0) + 1) = cV(\nu_0)(V(\nu_0)+1)\left(\frac{\E_{\nu_0}[X]}{B}\right)^2 
\]
Since $\E_{\nu_0}[X] \le B$, 
\[
\left(\frac{\E_{\nu_0}[X]}{B}\right)^2 \le \frac{\E_{\nu_0}[X]}{B}.
\]
Hence the numerator can be written as
\[
1+(1+c)V(\nu_0) + O\left(V(\nu_0)(V(\nu_0) +1) \frac{\E_{\nu_0}[X]}{B}\right).
\]
Combining this with the denominator gives
\[
V(\nu_\eps) + 1 = 
\left[1+(1+c)V(\nu_0) + O\left(V(\nu_0)(V(\nu_0) +1) \frac{\E_{\nu_0}[X]}{B}\right)\right] 
\cdot 
\left[1 + O\left(V(\nu_0)\frac{\E_{\nu_0}[X]}{B}\right)\right].
\]
Expanding we see
\begin{align*}
    V(\nu_\varepsilon)+1
&=
1+(1+c)V(\nu_0)
+
O\left(
V(\nu_0)(V(\nu_0)+1)
\frac{\mathbb{E}_{\nu_0}[X]}{B}
\right)
\\
&\quad+
O\left(
\bigl(1+(1+c)V(\nu_0)\bigr)
V(\nu_0)
\frac{\mathbb{E}_{\nu_0}[X]}{B}
\right)
\\
&\quad+
O\left(
V(\nu_0)^2(V(\nu_0)+1)
\left(
\frac{\mathbb{E}_{\nu_0}[X]}{B}
\right)^2
\right).
\end{align*}
We keep the first error term as is. For the second error term, since 
\[
1+(1+c)V(\nu_0) = O\left(V(\nu_0) +1\right),
\]
then the second error term becomes identical to the first. Next, factor the third error term as 
\[
\left(V(\nu_0) \frac{\E_{\nu_0}[X]}{B}\right)
\left(V(\nu_0)(V(\nu_0)+1) \frac{\E_{\nu_0}[X]}{B}\right).
\]
Since by assumption 
\[
\frac{B}{\E_{\nu_0}[X]} \gg V(\nu_0) +1,
\]
then both
\[
1 \gg (V(\nu_0) + 1) \frac{E_{\nu_0}[X]}{B}, 
\quad \text{ and }\quad
1 \gg V(\nu_0) \frac{E_{\nu_0}[X]}{B}.
\]
Thus, this error term has a term on the scale of the other two, multiplied by a scale much smaller than $1$, making the third error term negligible, and can be absorbed by the other two. Therefore, we see
\[
V(\nu_\eps) = (1+c)V(\nu_0) + O\left(
V(\nu_0)(V(\nu_0)+1)
\frac{\mathbb{E}_{\nu_0}[X]}{B}
\right),
\]
making $V(\nu_\eps) > cV(\nu_0)$. Corollary~\ref{cor:sample_size} then gives 
\[
m = \Omega \left(\frac{1}{\eps}\right),
\]
which we substitute by our choice of epsilon to be 
\[
m = \Omega\left(\frac{1}{V(\nu_0)}\left(\frac{B}{\E_{\nu_0}[X]}\right)^2\right).
\]
\end{proof}

So far our argument has treated $\nu_0$ and $\nu_\varepsilon$ as abstract distributions on $[0,B]$. For the lower bound to apply to importance sampling, we show that these distributions can arise from actual importance samplers.
\begin{proposition}
    Let $B\ge 1$, and let $\nu \in \cP([0,B])_+$. Further suppose 
    \[
    \nu(\{0\}) >0, \qquad 0<\E_\nu[X] \le 1, \qquad 1-\E_\nu[X] \le B\nu(\{0\}).
    \]
    Then there exist probability measures $P\ll Q$, an event $A$, and likelihood ratio 
    $$\frac{dP}{dQ}\in[0,B]$$
    such that 
    \[
    \1_A \frac{dP}{dQ} \sim_Q \nu, \quad \text{and} \quad P(A)= \E_\nu[X].
    \]
    Also, if $\nu_0$ satisfies the above conditions, then 
    \[
    \nu_\eps = (1-\eps) \nu_0 + \eps\delta_B, \qquad 0\le \eps\le 1
    \]
    also satisfies them so long as
    \[
    0 \le \eps \le \frac{1-\E_{\nu_0}[X]}{B-\E_{\nu_0}[X]}.
    \]
\end{proposition}
\begin{proof}
    Let $A = (0,B]$ and set $\nu = Q$. Define 
    \[
    w(x) = 
    \begin{dcases}
        x, & x>0,\\
        \frac{1-\E_\nu[X]}{\nu(\{0\})}, & x=0.
    \end{dcases}
    \]
    By the assumptions, $w(x) \in [0,B]$, and 
    \[
     \int w \:dQ = \E_\nu[X] +1 - \E_\nu[X] = 1.
    \]
    Hence 
    $w = {dP}/{dQ}$
    for some probability measure $P\ll Q$. Furthermore, 
    \[
    \1_A(x) \frac{dP}{dQ}(x) = x
    \]
    for all $x\in [0,B]$, so 
    \[
    \mathcal L\left(\1_A \frac{dP}{dQ}\right) = \nu.
    \]
    Also, 
    \[
    P(A) = \int_A \frac{dP}{dQ} \,dQ = \int_{(0,B]} x \,d\nu = \E_\nu[X].
    \]
    Now, let $\nu_0$ satisfy the conditions of the proposition and let $\nu_\eps = (1-\eps)\nu_0 + \eps \delta_B$ for $\eps \in [0,1)$. Then 
    \[
    \nu_\eps(\{0\}) = (1-\eps)\nu_0(\{0\}) >0,
    \]
    and
    \[
    \E_{\nu_\eps}[X] = (1-\eps) \E_{\nu_0}[X] + \eps B.
    \]
    Enforcing $\E_{\nu_\eps}[X]<1$ gives
    \[
    \eps \le \frac{1-\E_{\nu_0}[X]}{B-\E_{\nu_0}[X]}.
    \]
    Finally,
    \[
    1-\E_{\nu_\eps}[X] = (1-\eps) (1-\E_{\nu_0}[X])-\eps(B-1) \le B\nu_\eps(\{0\}),
    \]
    hence $\nu_\eps$ satisfies all of the assumptions.
\end{proof}

\subsection{Constructing a valid upper bound}

The results above do not say that a good $U$ is impossible. The bound $0\le X\le B$ lets us construct one. Since
\[
V(\nu) = \frac{\E_\nu[X^2]}{\E_\nu[X]^2} -1,
\]
it is enough to find a lower bound $L_1$ on $\E_\nu[X]$ and an upper bound $U_2$ on $\E_\nu[X^2]$. If, with sufficient probability,
\[
L_1\le \E_\nu[X] \quad \text{ and } \quad \E_\nu[X^2] \le U_2,
\]
then
\[
V(\nu) \le \frac{U_2}{L_1^2} -1.
\]
If each of the two bounds fails with probability at most $\eta/2$, then this holds with probability at least $1-\eta$.

We now apply this idea separately to $X$ and $X^2$. After dividing by $B$ and $B^2$, both random variables lie in $[0,1]$, so the same concentration inequality will be used for each. We use Hoeffding's bound~\citep[Theorem~1]{hoeffding1963probability} for a $[0,1]$-valued random variable with mean $\mu$, expressed through the KL divergence between two Bernoulli distributions with parameters $x$ and $\mu$. Hoeffding showed that it holds for every random variable in $[0,1]$ with the same mean. For this reason, we use the binary KL divergence
\[
\kl(x\parallel \mu)
=
x\log\frac{x}{\mu}
+
(1-x)\log\frac{1-x}{1-\mu}.
\]
The bound says the following. If $Y_1,\dots,Y_m$ are i.i.d. copies of a $[0,1]$-valued random variable with mean $\mu$ and $\overline Y$ is the sample mean, then
\[
\Pr\{\overline Y \ge x\} \le e^{-m\kl(x \parallel \mu)} \qquad (x>\mu),
\]
and
\[
\Pr\{\overline Y \le x\} \le e^{-m\kl(x \parallel \mu)} \qquad (x<\mu).
\]
We first apply this to $X/B$. Its empirical mean is
\[
\hat \mu_1 = \frac{\overline{X}}{B},
\]
Starting from $\hat \mu_1$, we seek a lower bound which the true mean \(\mathbb E_\nu[X]/B\) falls below with probability at most \(\eta/2\). Set 
\[
\ell = \frac{\log(2/\eta)}{m},
\]
and let $\mu_1^-$ be a solution to 
\[
\kl(\hat \mu_1 \parallel \mu_1^-) =\ell,
\]
with $\mu_1^- =0$ when $\hat \mu_1=0$. By construction,
\[
e^{-m\kl( \hat{\mu_1} \parallel \mu_1^-)}= e^{-m\ell} = \frac{\eta}{2}.
\]
The bound therefore gives 
\[
\Pr \left\{\mu_1^- > \frac{\E_\nu[X]}{B}\right\} \le \frac{\eta}{2}.
\]
Thus, defining 
\[
L_1 := B\mu_1^-,
\]
we have
\[
\Pr \{L_1 > \E_\nu[X]\} \le \frac{\eta}{2}.
\]
We proceed similarly for the second moment. The sample mean is
\[
\hat \mu_2 = \frac{1}{mB^2}\sum_{i=1}^mX_i^2 . 
\]
Let $\mu_2^+$ solve 
\[
\kl(\hat \mu_2 \parallel \mu_2^+) = \ell,
\]
with $\mu_2^+ = 1$ when $\hat \mu_2=1$. Then 
\[
\Pr \left\{\mu_2^+ < \frac{\E_\nu[X^2]}{B^2} \right\} \le \frac{\eta}{2}.
\]
Defining
\[
U_2 := B^2\mu_2^+,
\]
we obtain
\[
\Pr\{U_2 < \E_\nu[X^2]\} \le \frac{\eta}{2}.
\]
We therefore define 
\[
U_{\mathrm{KL}} = \begin{dcases}
    \frac{U_2}{L_1^2} -1, & L_1 >0, \\
    +\infty, & L_1 =0.
\end{dcases}
\]
When $L_1=0$, the sample does not provide a true lower bound on the mean, and we define it as $+\infty$.
\begin{proposition}\label{prop2}
    For every $\nu\in \cP([0,B])_+$, 
    \[
    \Pr_{\nu}(U_{\mathrm{KL}} \ge V(\nu)) \ge 1-\eta.
    \]
\end{proposition}
\begin{proof}
Applying the bound stated above to $X/B$ gives
\[
\Pr\{L_1>\E_\nu[X]\}\le \eta/2,
\]
while applying the same bound to $X^2/B^2$ gives
\[
\Pr\{U_2<\E_\nu[X^2]\}\le \eta/2.
\]
By the union bound, both inequalities hold simultaneously with probability at least
$1-\eta$. If $L_1=0$, then $U_{\mathrm{KL}}=+\infty$. Otherwise, on this event,
\[
U_{\mathrm{KL}}
=
\frac{U_2}{L_1^2}-1
\ge
\frac{\E_\nu[X^2]}{\E_\nu[X]^2}-1
=
V(\nu).
\]
\end{proof}

\subsection{Extending the bound to general importance sampling}\label{sec:def_mix}
Although our established bound is valid only for bounded importance sampling terms, this assumption can be enforced in a general importance sampling problem by slightly modifying the proposal distribution. The following is a known result due to \citet{hesterberg1995weighted}. One can obtain a deterministic bound on the importance weights by mixing the proposal with the original distribution. Let $\widetilde Q$ be a possible proposal distribution to be used in the importance sampling procedure, and define the \textit{defensive mixture}, 
\[
Q_\gamma = (1-\gamma)P +\gamma \widetilde Q, \qquad 0\le\gamma <1.
\]
Since $Q_\gamma(S) \ge (1-\gamma)P(S)$ for every event $S$, then we have $P \ll Q_\gamma$ under any $\widetilde Q$. Also,
\[
\frac{dP}{dQ_\gamma} \le \frac{1}{1-\gamma}
\]
almost surely. Thus, for 
\[
X = \1_A \frac{dP}{dQ_\gamma},
\]
we have the deterministic bound
\[
0\le X\le B, \qquad B = \frac{1}{1-\gamma}.
\]
The existence of this bound again does not imply that the relative variance is small. From the above we have $X^2 \le BX$. Using $\E_{Q_\gamma}[X] = p$, we see
\[
\E_{Q_\gamma}[X^2] \le Bp,
\]
and hence 
\[
V(\mathcal L_{Q_\gamma}(X)) = \frac{\E_{Q_\gamma}[X^2]}{p^2}-1 
\le 
\frac{B}{p}-1 
= 
\frac{1}{(1-\gamma)p}-1.
\]

Even if $p$ was known, no better universal bound is possible using only $B$ and $p$. To see this, consider
\[
X =
\begin{cases}
B, & \text{with probability } p/B,\\
0, & \text{otherwise}. 
\end{cases}
\]
Then $\E[X]=p$ and $\E[X^2]=Bp$, so equality holds in the bound above.

To understand the scale of this bound, consider ordinary Monte Carlo, where $X=\1_A$, and its relative variance is
\[
V(\mathcal L_P(X))
= \frac{p(1-p)}{p^2}
= \frac{1}{p}-1.
\]
Since $\gamma<1$, the upper bound for the defensive mixture satisfies
\[
\frac{1}{(1-\gamma)p}-1
\ge \frac{1}{p}-1.
\]
Thus, even if $p$ was known, this bound would not establish that the defensive mixture has smaller relative variance than ordinary Monte Carlo.

The defensive mixture therefore provides a setting in which the deterministic bound $B$ required by our theory is known, while $B$ alone gives little information about the actual relative variance. We use this proposal in the experiments of Appendix~\ref{sec:experiments}. There, with $\gamma=1/2$ and $p\approx 5.7\times 10^{-6}$, the actual relative variance is close to $1$, whereas the universal upper bound is about $3.5\times 10^5$. The experiments illustrate how many observations are needed before a valid upper bound computed from the observed samples can become close to the actual relative variance, as characterized by Corollary~\ref{cor:sample_size}.

\subsection*{Review of the literature}
Several works study how many samples importance sampling needs in order to be accurate. Agapiou et al.~\citep{agapiou2017importance} show that the error of an importance sampling estimator is controlled by the second moment of the likelihood ratio between the target and the proposal, and relate it to the effective sample size. Sanz-Alonso~\citep{sanzalonso2018importance} gives necessary sample-size conditions for importance sampling using information-theoretic arguments. Chatterjee and Diaconis~\citep{chatterjee2018sample} show that, in a fairly general setting, the number of samples that is necessary and sufficient is approximately the exponential of the Kullback--Leibler divergence between the target and the proposal. They also show that the empirical variance is an unreliable test of convergence, since it can be small even when the sample is far too small for the estimate to be accurate. Choi and Glynn~\citep{choi2025logarithmic} reach the same conclusion for the sample relative variance in rare-event simulation, using large deviations. Our lower bound is closest in spirit to these observations, and applies to every valid upper bound constructed from the observed terms.

Our problem is also an instance of inference that is valid for every distribution on a known bounded interval. Romano and Wolf~\citep{romano2002explicit} give a general construction of confidence intervals with guaranteed coverage at every sample size. Our main result goes in the opposite direction by showing how large any valid upper bound must remain at a given sample size. The argument compares two distributions that a sample rarely distinguishes, which is a classical technique. A related lower bound is due to Dagum et al.~\citep{dagum2000optimal}, who show that estimating the mean of a bounded random variable to fixed relative accuracy requires a number of samples inversely proportional to the mean when the variance is small, by a contamination argument of the same kind.

Finally, relative error can be controlled when structural information about the model is available. L'Ecuyer et al.~\citep{lecuyer2010asymptotic} give model-based conditions under which relative moments of an importance sampling estimator remain bounded as the event becomes rarer, including conditions relevant to the reliability of the empirical variance. Hartmann and Richter~\citep{hartmann2024nonasymptotic} give nonasymptotic bounds on relative error in terms of the deviation of the proposal from the zero-variance proposal.

\bibliographystyle{plainnat}
\bibliography{references}

\appendix
\section{Acknowledgments}
We would like to thank Sourav Chatterjee for his valuable comments and suggestions that contributed to the development of this work.

\section{Experiments}\label{sec:experiments}
We illustrate the results in three examples. In each, $p$ and $V$ are computed exactly, or by a deterministic calculation with controlled error, and are not estimated by simulation. Throughout we take $\eta=0.05$. For the numerical lower bounds obtained from Corollary~\ref{cor:sample_size}, we set $c=2$ and $\beta=0.1$.

\subsection{A finite Markov chain}
\label{sec:e1}

This example compares, for one importance sampler, the number of observations needed to estimate $p$ with the number needed before an upper bound on $V$ can be sufficiently close to $V$. 

Under $P$, the sample $Y$ is a path of $T$ steps of a time-inhomogeneous Markov chain on five states, and $A$ is the event that the chain is in a designated failure state at the final step. We take $T\in\{20,50\}$. Both $p$ and the moments of $X$ are computed exactly by a recursion over the states, and $p\approx 5.73\times 10^{-6}$ for both values of $T$. The proposal is the defensive mixture $Q_\gamma$ with $\gamma=1/2$, so that $B=2$. Here $\widetilde Q$ is a Markov chain whose transitions are tilted toward the failure state. The tilting is close to the one that gives zero variance, but it is deliberately perturbed, so that $\widetilde Q$ is a good proposal but not a perfect one. The relative variance is $V=1.02749$ for $T=20$ and $V=1.05616$ for $T=50$. For comparison, ordinary Monte Carlo has relative variance $1/p-1\approx 1.74\times 10^{5}$, and the bound $B/p-1$ from section \ref{sec:def_mix} is approximately $3.49\times 10^{5}$.

Since the relative mean squared error of $\hat p_n$ is $V/n$, already $n=100$ observations give a relative root mean squared error of about $10\%$.

Now let $\nu_0$ be the law of $X$ under $Q_\gamma$. Table~\ref{tab:e1} gives the value $\eps_c$ at which $V(\nu_\eps)$ first reaches $2V(\nu_0)$, and the lower bound on $m$ from Corollary~\ref{cor:sample_size}. For $T=20$, an upper bound satisfying \eqref{eq:upper_bound} can be at most $2V$ with probability $0.9$ only if $m\ge 3.42\times 10^{11}$. This is more than $10^{9}$ times the $100$ observations that suffice to estimate $p$. We know $V$ here only because we computed it from the transition probabilities of the chain, whereas the lower bound concerns upper bounds computed from $X_1,\dots,X_m$ and $B$.

\begin{table}[h]
\centering
\begin{tabular}{cccc}
\toprule
$T$ & $V$ & $\eps_c$ & lower bound on $m$ \\
\midrule
$20$ & $1.02749$ & $8.442311\times 10^{-12}$ & $3.423673\times 10^{11}$ \\
$50$ & $1.05616$ & $8.677891\times 10^{-12}$ & $3.330731\times 10^{11}$ \\
\bottomrule
\end{tabular}
\caption{The finite Markov chain example with $\gamma=1/2$ and $B=2$. The last column is the lower bound on $m$ from Corollary~\ref{cor:sample_size}.}
\label{tab:e1}
\end{table}

Figure~\ref{fig:e1} below shows the bound $U_{\mathrm{KL}}$ constructed just before Proposition~\ref{prop2} for $m\in\{10^4,\,5\times 10^4,\,10^6\}$, computed on $100$ independent samples for each $m$.
It is finite, but many orders of magnitude larger than $V$. The curve in the figure is $V(\nu_{\eps_m})$, where $\eps_m=1-(\eta/(1-\beta))^{1/m}$.
By Theorem~\ref{thm_1}, an upper bound satisfying \eqref{eq:upper_bound} cannot be below this curve with probability more than $0.9$.

\begin{figure}[h]
\centering
\includegraphics[width=0.9\linewidth]{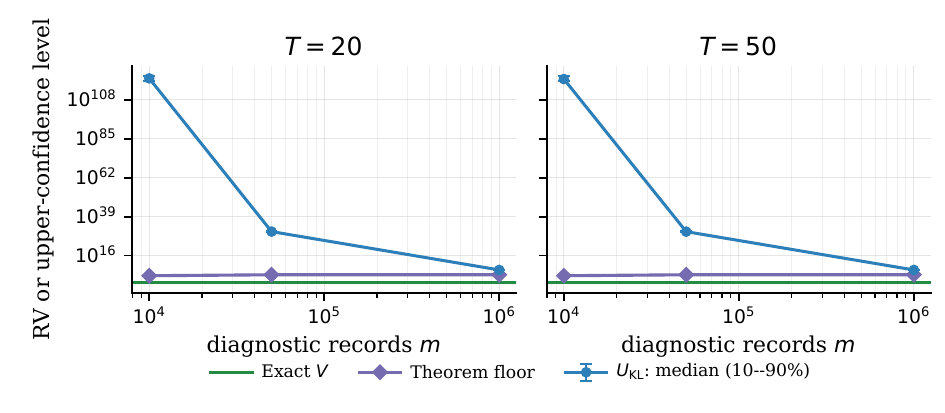}
\caption{The finite Markov chain example. The exact relative variance is close to $1$. The curve is $V(\nu_{\eps_m})$. The points and bars show the median and the $10$--$90\%$ range of $U_{\mathrm{KL}}$ over $100$ independent samples.}
\label{fig:e1}
\end{figure}

\subsection{A family of distributions with known moments}
\label{sec:e2}

This example examines \(U_{\mathrm{KL}}\) and the lower bound of Corollary~\ref{cor:sample_size} over a range of means, relative variances, and caps. Here \(\nu_0\) is not tied to a particular importance sampler. Instead, for each chosen mean \(u\) and relative variance \(V(\nu_0)\), we construct a simple three-point distribution
\[ \nu_0=\alpha_0\delta_0+\alpha_u\delta_u+\alpha_v\delta_v, \]
where \(\alpha_0,\alpha_u,\alpha_v\) are probabilities, \(v=2u(1+V(\nu_0))\), and the probabilities are chosen so that
\[ \mathbb{E}_{\nu_0}[X]=u \]
and the relative variance is \(V(\nu_0)\). We consider every combination of
\[ u\in\{10^{-2},10^{-4},10^{-6}\},\qquad V(\nu_0)\in\{0.1,1,10\},\qquad B\in\{1,2,10\}, \]
which gives \(27\) distributions.

For each distribution and each $m\in\{10^3,10^4,10^5,10^6\}$, we drew $10{,}000$ samples of size $m$ and computed $U_{\mathrm{KL}}$. The guaranteed coverage is $0.95$. In every case, $U_{\mathrm{KL}}\ge V(\nu_0)$ held in all $10{,}000$ samples, and an exact calculation at $m=1000$ for three of the distributions gave the same result. Thus $U_{\mathrm{KL}}$ is valid on this family.

\begin{figure}[H]
\centering
\includegraphics[width=0.69\linewidth]{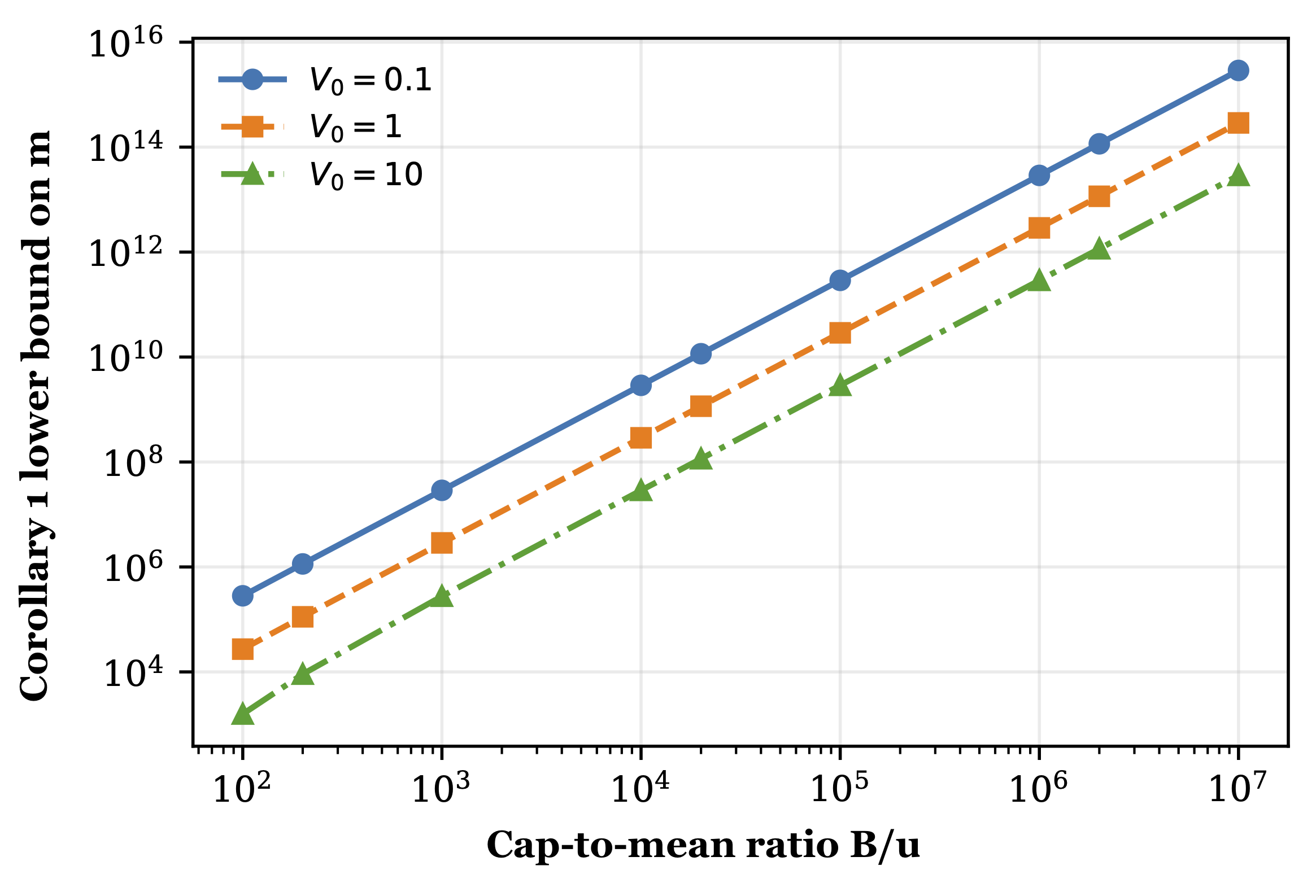}
\caption{The lower bound on $m$ from Corollary~\ref{cor:sample_size} for the $27$ three-point distributions. The lower bound grows rapidly with the cap-to-mean ratio $B/u$.}
\label{fig:e2}
\end{figure}

Figure~\ref{fig:e2} shows the lower bound on $m$ for each distribution. It grows with the ratio $B/u$: the smaller $u$ is compared with $B$, the smaller the mass at $B$ that doubles $V(\nu_0)$. The figure shows that a growth of $B/u$ by a factor of $10$ corresponds to a growth of the lower bound by a factor of $100$, which exactly fits the statement made in Corollary~$\ref{cor:scaling}$.

\subsection{A Gaussian example}
\label{sec:e3}

This example shows that the gap observed in the first example is not limited to a finite state space.

Under $P$, let $Z_1,\dots,Z_T$ be i.i.d.\ standard normal, let $S_T=Z_1+\dots+Z_T$, and let
\[
A=\left\{S_T\ge\sqrt T\,\Phi^{-1}(1-10^{-6})\right\},
\]
so that $p=10^{-6}$ exactly. The proposal is again $Q_\gamma$ with $\gamma=1/2$ and $B=2$. Here $\widetilde Q$ makes the $Z_t$ i.i.d.\ normal with mean $u/\sqrt T$ and variance $1$, which shifts the mean of $S_T/\sqrt T$ from $0$ to $u$. We consider $u\in\{3,\,4,\,\Phi^{-1}(1-10^{-6})\}$. Writing $z=S_T/\sqrt T$, the likelihood ratio is
\[
\frac{dP}{dQ_\gamma}=\frac{1}{1-\gamma+\gamma\exp(uz-u^2/2)}.
\]
Both the event and the likelihood ratio depend only on $z$. Since the distribution of $z$ is the same for every $T$, the relative variance $V$ is also the same for every $T$. We compute $V$ numerically from this one-dimensional distribution.

\begin{figure}[H]
\centering
\includegraphics[width=0.72\linewidth]{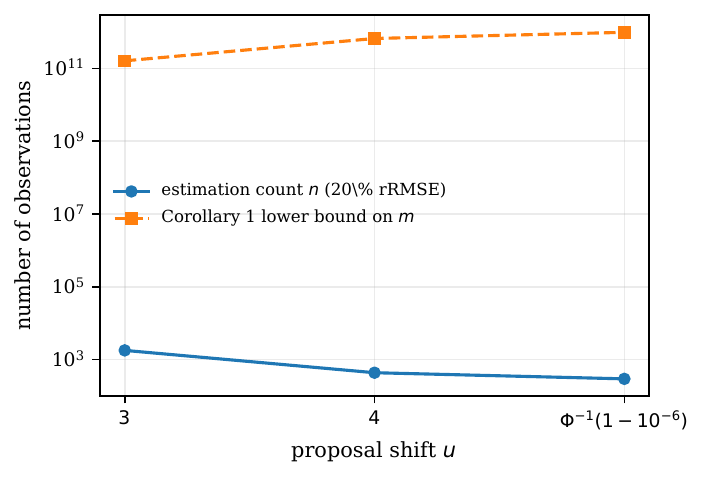}
\caption{The Gaussian example. The estimation count $n$ gives a relative root mean squared error of $20\%$. The second curve is the lower bound on $m$ from Corollary~\ref{cor:sample_size} for a factor-two upper bound. The two sample requirements differ by many orders of magnitude.}
\label{fig:e3}
\end{figure}

Table~\ref{tab:e3} gives the exact relative variance for each $u$, and the number of observations $n=\lceil V/0.2^2\rceil$ for which the relative root mean squared error of $\hat p_n$ is $20\%$. The lower bound on $m$ from Corollary~\ref{cor:sample_size} exceeds $n$ by a factor between $9.05\times 10^{7}$ and $3.33\times 10^{9}$. The smallest factor occurs for $u=3$, where $V$ is largest. Figure~\ref{fig:e3} places these two sample sizes on the same scale.

\begin{table}[h]
\centering
\begin{tabular}{ccc}
\toprule
$u$ & $V$ & $n$ \\
\midrule
$3$ & $71.4767096$ & $1787$ \\
$4$ & $17.3917930$ & $435$ \\
$\Phi^{-1}(1-10^{-6})$ & $11.7737529$ & $295$ \\
\bottomrule
\end{tabular}
\caption{The Gaussian example with $\gamma=1/2$ and $B=2$. Here $n$ is the number of observations for which the relative root mean squared error of $\hat p_n$ is $20\%$.}
\label{tab:e3}
\end{table}

\end{document}